\documentclass[a4paper,10pt,reqno, english]{amsart}

\usepackage{amsmath,amssymb,amscd,amsthm,amsfonts}
\usepackage{graphicx,subfigure}
\usepackage{hyperref}
\usepackage{dsfont}
\usepackage[nobysame, alphabetic]{amsrefs}
\usepackage{tikz}
\usepackage[capitalise]{cleveref}
\usepackage{mathrsfs}
\usepackage{enumitem}

\newtheorem{theorem}{Theorem}
\newtheorem{lemma}{Lemma}

\newtheorem{definition}{Definition}

\newcommand{\Z}{\mathds{Z}}

\def\zz{\mathds{Z}}

\def\rr{\mathds{R}}

\title{Partitions of mass assignments with hypercubes}
\hypersetup{
  pdftitle={Partitions of mass assignments with hypercubes},
  pdfauthor={Emmett Mighdoll and Pablo Sober\'on}
}

\author[Mighdoll]{Emmett Mighdoll}\address{Carleton College, Northfield, MN 55057, United States}
\email{mighdolle@carleton.edu}

\author[Sober\'on]{Pablo Sober\'on}\address{Baruch College \& The Graduate Center, City University of New York, One Bernard Baruch Way, New York, NY 10010, United States} 
\email{psoberon@gc.cuny.edu}

\thanks{The research of E. Mighdoll was supported by NSF grant DMS-2349366 and by Jane Street.  The research of P. Sober\'on is supported by NSF CAREER grant DMS-2237324 and a PSC-CUNY Track 1 award.}



\begin{document}

\begin{abstract}
We extend mass equipartition results with hypercubes to mass assginments.  A mass assignment to $k$-dimensional subspaces in $\mathbb{R}^d$ is a way to continuously assign finite smooth measures to all $k$-dimensional linear spaces of $\mathbb{R}^d$.  We show that for every $d+1$ mass assignments to the $k$-dimensional linear subspaces of $\rr^d$, there exists a $k$-dimensional subspace $L$ and a hypercube in $L$ that halves each of the $d+1$ masses assigned to $L$.  Moreover, $k-1$ directions of $L$ can be fixed in advance.
\end{abstract}

\maketitle

\section{Introduction}

The goal of this manuscript is to present a common generalization of two extensions of the Stone--Tukey theorem \cite{Stone1942}, known colloquially as the ham sandwich theorem.  The ham sandwich theorem states that \textit{for any $d$ finite smooth measures on $\rr^d$, there exists a hyperplane that simultaneously halves each mass}.  This result was first proved for $d=3$ by Banach using the Borsuk--Ulam theorem \cite{Steinhaus1938} and has become one of the most famous mass partition results.

Mass partition problems, in which the goal is to split several measures evenly according to geometric constraints for the cut, provide a clear connection between topological methods, combinatorics, and discrete geometry \cites{Zivaljevic2017, RoldanPensado2022}.  For the rest of the manuscript, we consider a \textit{mass} on $\rr^d$ a finite smooth measure on $\rr^d$.

One of the first variations of the ham sandwich theorem was due to Stone and Tukey themselves, in which they proved that \textit{for any $d+1$ masses in $\rr^d$, there exists a sphere that contains exactly half of each mass}.  In other words, using spheres instead of hyperplanes allows us to halve one more mass, which is optimal.  It is natural to ask which other shapes can be used to replace spheres in this context.  There are positive results for wedges \cites{Barany2002, schnider2019equipartitions, Soberon2023} and for convex sets containing the same fraction (not necessarily 1/2) of each mass \cites{Blagojevic2007, Akopyan2013, Aichholzer2018}.  Recently, Schnider and Sober\'on showed that one can halve any $d+1$ masses using a hypercube or a cylinder instead of a sphere \cite{Schnider2025}.

Another variant of mass partition problems that has garnered significant research interest is the problem of partitioning mass assignments.  The intuitive idea is the following.  The ham sandwich theorem allows us to halve any two masses in $\rr^2$.  However, now consider the scenario in which we continuously assign three masses to every plane in $\rr^3$.  The freedom to choose the plane allows us to guarantee the existence of one plane in which we can halve the three assigned masses.  Moreover, it suffices to consider planes that contain the $z$-axis to achieve this.

The first results for mass assignments are due to Schnider \cite{Schnider:2020kk}.  Since then, there have been extensions to algorithmic versions \cite{Pilz2021} and nested versions \cite{AxelrodFreed2024}.  The topological methods arising from solving mass assignment versions of existing problems in mass partitions and discrete geometry are new and interesting \cites{Blagojevic2023, camarena2024center, Blagojevic2025}.  Recently, Sober\'on and Lessure showed that the sphere extension of the ham sandwich theorem has a mass assignment version \cite{Lessure2027}: \textit{for any $d+1$ mass assignments to the $k$-dimensional linear spaces in $\rr^d$, there exists a $k$-dimensional space $L$ and a sphere $S$ of $L$ that contains exactly half of each of the $d+1$ masses assigned to $L$}.  The goal of this manuscript is to extend the Lessure--Sober\'on result to hypercubes.  Let us define mass assignments properly before stating our main theorem.

To define a mass assignment, consider $V_k(\rr^d)$ the Stiefel manifold of orthonormal $k$-frames in $\rr^d$.  The orthogonal group $O(k)$ acts on $V_k(\rr^d)$ by right multiplication.  For $\bar{v}=(v_1,\dots,v_k) \in V_k(\rr^d)$, multiplication by an element of $O(k)$ corresponds to an orthonormal change of variables in $\operatorname{span}\{v_1,\dots,v_k\}$. Let $\mathcal{M}(\rr^k)$ be the space of masses on $\rr^k$, equipped with the weak topology.  A mass assignment to the $k$-spaces of $\rr^d$ consists of a continuous function $\mu: V_k(\rr^d) \to \mathcal{M}(\rr^k)$ such that, for all $\bar{v} \in V_k(\rr^d)$, all $U \in O(k)$, and all Borel sets $A \subseteq \rr^k$, $\mu(\bar{v}\cdot U) (A) = \mu(\bar{v}) (U^{-1}A)$.  Intuitively, we continuously assign a mass to $\operatorname{span}\{v_1,\dots,v_k\}$.  For a mass assignment $\mu$ and a $k$-dimensional subspace $L$ of $\rr^d$, we denote by $\mu^L$ the mass assigned to $L$ by $\mu$. 

For the theorem below we consider \textit{degenerate} hypercubes valid.  These are the weak limits of hypercubes, which are the intersections of any finite family of half-spaces whose normal vectors are pairwise orthogonal.

\begin{theorem}\label{thm:main}
    Let $1 \le k \le d$ be integers, let $\mu_1,\dots,\mu_{d+1}$ be $d+1$ mass assignments to the $k$-dimensional subspaces of $\rr^d$, and let $L'$ be a fixed $(k-1)$-dimensional subspace of $\rr^d$.  Then, there exist a $k$-dimensional subspace $L$ of $\rr^d$ and a hypercube $K \subset L$ such that $L' \subset L$ and $\mu_i^L(K) = \frac{1}{2}\mu_i^L(L)$ for $i=1,\dots,d+1$.
\end{theorem}

Our proof involves a modification of the proof Schnider and Sober\'on for equipartition of measures using hypercubes \cite{Schnider2025}, and Borsuk--Ulam-type theorems for Stiefel manifolds.

\section{Topological lemma}

The main idea in the proof will be to use a subset of $V_{d+1}(\rr^{d+1})$ to parametrize a space of $k$-dimensional hypercubes of $\rr^d$.  Moreover, we will parametrize hypercubes such that the affine $k$-dimensional flat that contains them also contains the origin and $k-1$ fixed directions.

This is a consequence of a Borsuk--Ulam-type theorem for Stiefel manifolds from Chan, Chen, Frick, and Hull.

If we consider $\zz_2=\{-1,1\}$ with multiplication, there is a canonical free action of $(\zz_2)^{k}$ on $V_k(\rr^d)$.  For $\overline{\lambda} = (\lambda_1,\dots,\lambda_k) \in (\zz_2)^{k}$ and $\overline{v}=(v_1,\dots,v_k) \in V_k(\rr^d)$, we define the action $\overline{\lambda} \cdot \overline{v} = (\lambda_1v_1,\dots,\lambda_k v_k)$.  We have a similar action of $(\zz_2)^{k}$ in $R_{d,k} := \rr^{d-k} \times \rr^{d-k+1}\times \dots \times \rr^{d-1}$.  For $\overline{x} = (x_{d-k},\dots,x_{d-1}) \in R_{d,k}$ we define $\overline{\lambda}\cdot \overline{x} = (\lambda_1 x_{d-k},\dots, \lambda_k x_{d-1})\in R_{d,k}$.

\begin{theorem}[Chan et al. 2020 \cite{Chan2020}]\label{thm:CCFH}
    Every continuous $(\Z_2)^{d+1}$-equivariant function $g:V_{k}(\rr^d) \to R_{d,k}$ has a zero.
\end{theorem}

The Chan--Chen--Frick--Hull theorem has recently had many applications to mass partition problems and extensions of the Goodman--Pollack transversal theorem \cites{AxelrodFreed2024, Manta2024, McGinnis2026, Sadovek2026}.

We will use the \textit{north} direction $N:= (0,\dots,0,1) \in \rr^{d+1}$.
\begin{definition}
    We define $N_{d+1}\subset V_{d+1}(\rr^{d+1})$, which we call the set of \textit{north-facing} frames, as the elements $(v_0,v_1,\dots, v_d) \in V_{d+1} (\rr^{d+1})$ such that $N \in \operatorname{span}(v_0,v_d)$.
\end{definition}

The set of north-facing frames has a $\zz_2$ action defined by $-(v_0,\dots,v_d) = (-v_0,v_1,\dots,v_d)$ (i.e., we only switch the sign of $v_0$).  We also use the standard $\zz^2$ action on $\rr^d$. 

\begin{lemma}\label{lem:important}
    Let $q_0,\dots,q_d$ be $d+1$ vectors in $\rr^{d+1}$.  For every continuous $\zz_2$-equivariant function $f: N_{d+1}\to \rr^d$ there exists $\bar{p}=(p_0,\dots,p_d) \in N_{d+1}$ such that $f(\bar{p}) = 0$ and such that for all $0 \le i \le d$ we have
    \[
    q_i \in \operatorname{span}\{p_d,p_0,\dots,p_i\}.
    \]
\end{lemma}

\begin{proof}
    Given a $\Z_2$-equivariant function $f:N_{d+1}\to \rr^{d+1}$, our first goal is to extend it to a $(\zz_2)^{d+1}$-equivariant function $g:V_{d+1}(\rr^{d+1})\to R_{d+1,d+1}$.  We denote $g(v_0,\dots,v_d) = (x_{0},\dots,x_d)$, where $x_i \in \rr^i$.  We consider $\rr^0 = \{0\}$ for this problem.

    Let $H = \operatorname{span}\{v_0,v_d\}$.  If $N \in H$, then $\overline{v}\in N_{d+1}$.  Otherwise, consider $\tau = \operatorname{dist}(N,H)>0$, and let $q \in H$ be the orthogonal projection of $N$ onto $H$.

    Let us first define $x_d$.  If $\tau \ge 1/2$, then we define $x_d = \overline{0}\in \rr^d$.  If $\tau < 1/2$, then consider the rotation $\rho$ in $\operatorname{span}\{N,q\}$ that takes $q$ to $N$, and extend $\rho$ to a rotation of $\rr^{d+1}$.  Let $v_i' = \rho(v_i)$ for all $i$.  Notice that $\overline{v}' = (v'_0,\dots,v_d') \in N_{d+1}$.  Therefore, we can define $x_d = (1-2\tau)f(v')$.

    For $i=1,\dots, d-1$, we define
    \[
    x_{i} = \begin{bmatrix}
        \langle v_{i}, q_{i-1} \rangle \\
        \langle v_{i}, q_{i-2} \rangle \\
        \vdots \\
        \langle v_{i}, q_{0} \rangle \\
        \langle v_i, N \rangle
    \end{bmatrix} \in \rr^{i},
    \]

    where $\langle \cdot, \cdot \rangle$ denotes the dot product.  Finally, we have $x_0 = 0$.
    
    The function $g:V_{d+1}(\rr^{d+1})\to R_{d+1,d+1}$ is $(\Z_2)^{d+1}$-equivariant. By \cref{thm:CCFH}, it must have a zero $\overline{p}$.

    In particular, this means that $\langle N, v_i \rangle = 0$ for $i=1,\dots, d-1$, so $N \in \operatorname{span}\{p_0,p_d\}$, which implies that $\overline{v}\in N_{d+1}$.  In this case, $0= x_d = f(\overline{p})$.  Additionally, $\langle p_i, q_j\rangle = 0$ when $d>i > j$.  This implies that $q_i \in \operatorname{span}\{p_d,p_0,\dots,p_i\}$, as we wanted to show.
\end{proof}

\section{Main proof}

Now we are ready to prove \cref{thm:main}.

\begin{proof}
    Let $\mu_1,\dots,\mu_{d+1}$ be mass assignments to the $k$-dimensional spaces of $\rr^d$.  

    We first embed $\rr^d$ into $\rr^{d+1}$ by appending a coordinate $1$, namely $x \mapsto (x,1)$ and denotes $N = (0,\dots,0,1) \in \rr^{d+1}$.

    The main goal will be to construct two maps $L,C$ with domain $N_{d+1}$.  The output of $L$ will be a $k$-dimensional subspace of $\rr^d$, and $C(\overline{p})$ will be a subset of $L(\overline{p})$.  In particular, for $\overline{p} = (v_0,\dots,v_d)$ we want $C(\overline{p})$ to be
    \begin{itemize}
        \item a hypercube of $L(\overline{p})$ if $\langle v_0, N\rangle > 0$,
        \item a half-space of $L(\overline{p})$ if $\langle v_0, N \rangle =0$, or
        \item the complement of a hypercube of $L(\overline{p})$ if $\langle v_0, N \rangle<0$.
    \end{itemize}

    Moreover, we will make the construction so that $C(\overline{p})$ and $C(-\overline{p})$ are complementary in $L(\overline{p})$.  Recall that the action of $\Z_2$ on $N_{d+1}$ only changes the sign of $v_0$.
    
    If $\langle v_0, N\rangle > 0$, the line from the origin with direction $v_0$ intersects our embeded copy of $\rr^d$ in a point $(p_0,1)$, where $p_0 \in \rr^d$.  Since $N \in \operatorname{span}\{v_0, v_d\}$, we have $v_1,\dots, v_{d-1}$ are orthogonal to $N$, and therefore lie in $\rr^d$.  These form $d-1$ orthonormal vectors in $\rr^d$, so they can be completed to an orthonormal basis.  The completion of the basis is one of the two directions induced by the intersection of the plane $\operatorname{span}\{v_0, v_d\}$ with our copy of $\rr^d$.  Denote by $w$ one of these two directions.

    We will choose $L = \operatorname{span} \{w,v_1,\dots,v_{k-1}\}$ (abusing slightly the notation, we are removing the last coordinate $0$ in each $v_i$.

    The hypercube $C(\overline{p})$ has facets orthogonal to $w, v_1,\dots,v_{k-1}$, is centered at $p_0$ and is chosen such that $\mu_0^{L(\overline{p})}(C(\overline{p})) = \frac{1}{2}\mu_0^{L(\overline{p})}(L(\overline{p}))$.  Note that there may be a range of possible radii of the hypercube that satisfy this property.  This range is always an interval, so we choose its midpoint.

    If $\langle v_0, N\rangle < 0$, then we consider $L(\overline{p}) = L(-\overline{p})$ and $C(\overline{p}) = L(\overline{p}) \setminus C (-\overline{p})$.

    If $\langle v_0, N\rangle = 0$, then we must have $v_d = \pm N$, and we can have $w = v_0$.  We can define $L(\overline{p})$ as before, and in this case $C(\overline{p})$ is the half-space orthogonal to $v_0$ that halves $\mu^{L(\overline{p})}$ that contains rays in the direction $v_0$ (again, identifying vectors in $\rr^{d}$ with vectors in $\rr^{d+1}$ whose last coordinate is zero).

    Now consider the map
    \begin{align*}
        f: N_{d+1} & \to \rr^d \\
        \overline{p} & \mapsto (\mu_1^{L(\overline{p})}(C(\overline{p})-\frac{1}{2}\mu_1^{L(\overline{p})}(L(\overline{p})), \dots, \mu_d^{L(\overline{p})}(C(\overline{p})-\frac{1}{2}\mu_d^{L(\overline{p})}(L(\overline{p}))
    \end{align*}

    Let $q_0,\dots, q_{k-1}$ be a basis of $L'\subset \rr^d$.  The map $f$ is continuous and $\Z_2$-equivariant.  By \cref{lem:important}, it must have a zero such that for $i=0,\cdots, k-1$ we have $(q_i,1)\in \rr^{d+1}$ is contained in $\operatorname{span}\{v_d,v_0, \dots, v_i\} \subseteq \operatorname{span}\{v_d,v_0, \dots, v_{k-1}\}$.  Notice that the intersection of this linear span with our embedding of $\rr^d$ is exactly $L(\overline{p})$, which implies $L' \subseteq L$.

    A zero of this function implies that the hypercube $C(\overline{p})$ (or the hypercube formed by its complement if $\langle v_0, N\rangle <0$) halves each mass assigned to $L(\overline{p})$, as we wanted to show.
\end{proof}

\section{Remarks}

\cref{lem:important} does not use $q_k,\dots,q_d$.  It might be possible to introduce additional conditions to our hypercubes by using these additional vectors.  Alternatively, in the proof of \cref{lem:important} the terms of other for $\langle v_i, q_j\rangle$ with $j \ge k$ could be replaced by other functions whose zeros allow us to impose different geometric conditions on the problem.

The only property we use from hypercubes in $\rr^k$ is that they are symmetric with respect to $k$ pairwise orthogonal hyperplanes.  Therefore, our results hold for more general classes of sets.  In particular, we recover the Lessure--Sober\'on sphere equipartition results \cite{Lessure2027} without needing to use inversions.

\section*{AI disclosure}
This project was done without any use of AI.

\bibliography{refref}

\end{document}